\documentclass[11pt]{article}
\usepackage[T1]{fontenc}
\usepackage{lmodern,amsmath,amssymb,amsthm,booktabs}
\usepackage[margin=1in]{geometry}
\usepackage{microtype}
\usepackage{xcolor}
\definecolor{ink}{HTML}{165071}
\usepackage[colorlinks=true,linkcolor=ink,urlcolor=ink,citecolor=ink]{hyperref}
\hypersetup{pdftitle={Sharper Block-Preserving Permutation Codes: A Lean-Checked Strengthening of the GLN Separation Lemma},pdfauthor={Manny Villegas}}
\newtheorem{theorem}{Theorem}
\newtheorem{lemma}[theorem]{Lemma}

\newcommand{\E}{\mathbb E}
\newcommand{\Prb}{\mathbb P}

\newcommand{\Sym}{\operatorname{Sym}}
\newcommand{\card}[1]{\lvert #1\rvert}
\title{Sharper Block-Preserving Permutation Codes:\protect\\
\large A Lean-Checked Strengthening of the GLN Separation Lemma}
\author{Manny Villegas}
\date{29 December 2026}
\begin{document}
\maketitle
\begin{abstract}
Let $N=rm$, where $r$ blocks each have $m=2^{4n}$ positions.
A lemma of the GLN Lean project gives $2^{nN}$ block-preserving
permutations with pairwise Hamming distance greater than $N/2$ for
$n\ge3$. We count fixed subsets of independent relative permutations
and apply the GLN authors' greedy packing lemma. Weighting each agreement by $m/2$
gives at least $2^{(8n-5)N/4}$ codewords for $n\ge1$, covering
alphabets as small as 16. Lean 4 verifies this integer bound.
The counting and packing methods are classical.
\end{abstract}

\section{Setup and comparison}
Let $A$ be a finite alphabet of positive cardinality $m$ and let $I$ be a
set of $r$ blocks. Put $N=rm$ and $G=\Sym(A)^I$, acting on
$I\times A$ by $(i,x)\mapsto(i,g_i(x))$. The Hamming distance is
\[
 d(u,v)=\card{\{(i,x)\in I\times A:u_i(x)\ne v_i(x)\}}.
\]
For $m=2^{4n}$, the theorem \texttt{exists\_perms} in GLN's
\texttt{Mixing/PermutationCode.lean} \cite{gln}
guarantees $\card{C}\ge2^{nN}$ for $n\ge3$, with
$d(u,v)>N/2$ for distinct $u,v\in C$.
The existing proof estimates a ball in the larger space of all
functions $I\times A\to A$. Here the count retains the bijectivity
constraint in each block.

\begin{theorem}\label{thm:main}
For integers $n\ge1$ and $r\ge0$, let $m=2^{4n}$. There exists
$C\subseteq\Sym(A)^I$ with $\card C\ge 2^{(8n-5)N/4}$ and
$2d(u,v)>N$ for distinct $u,v\in C$.
\end{theorem}
In Lean the family may be indexed by any finite type of size at
most this bound. Strict separation forces the indexing map to be
injective. Since $4\mid m$, the division $N/4$ is exact. For $r=0$
the singleton containing the empty permutation suffices.

The submitted GLN patch proves $2^{(2n-2)N}$ for $n\ge2$. On that
range Theorem~\ref{thm:main} adds $3N/4$ to its exponent. At $n=1$
the new bound is $2^{3N/4}$. This last case does not assert $2^N$.

\begin{center}
\begin{tabular}{rrrrr}
\toprule
$n$ & $m$ & GLN & PR 150 & Theorem~\ref{thm:main} \\
\midrule
1 & 16 & $-$ & $-$ & $2^{3N/4}$\\
2 & 256 & $-$ & $2^{2N}$ & $2^{11N/4}$ \\
3 & 4096 & $2^{3N}$ & $2^{4N}$ & $2^{19N/4}$ \\
\bottomrule
\end{tabular}
\end{center}
\newpage
\section{Counting agreeing subsets}
For fixed $u\in G$ and uniformly distributed $v\in G$, let
$X=\card{\{(i,x):u_i(x)=v_i(x)\}}=N-d(u,v)$.
By composing $v_i$ on the left by $u_i^{-1}$, the distribution is
that of the total fixed point count across $r$ independent uniform
permutations.

\begin{lemma}\label{lem:moment}
For $r\ge1$ and every integer $k\ge0$,
\[
 \E\binom{X}{k}
 = \sum_{\substack{j_1+\cdots+j_r=k\\0\le j_i\le m}}
    \prod_{i=1}^r\frac{1}{j_i!}
 \le \frac{r^k}{k!}.
\]
Consequently $\Prb(X\ge k)\le r^k/k!$.
\end{lemma}
\begin{proof}
Slice each $k$-subset by blocks and write $j_i$ for the size
of its intersection with block $i$. Each agreeing subset contributes one to
$\binom Xk$. In block $i$, a prescribed $j_i$-subset is fixed by
exactly $(m-j_i)!$ permutations out of $m!$. There are
$\binom m{j_i}$ such subsets. The resulting factor is
$\binom m{j_i}(m-j_i)!/m!=1/j_i!$. Independence across blocks gives
the equality. Dropping the upper bounds $j_i\le m$ and applying
the multinomial theorem gives the inequality.
Since $\binom Xk\ge1$ whenever $X\ge k$, the last assertion follows.
\end{proof}

For $r\ge1$ and positive even $m$, let $B$ be the size of a closed
ball of radius $N/2$. Setting $k=N/2$ gives
\[
 \frac{B}{\card G}\le \frac{r^{N/2}}{(N/2)!}
 \le\left(\frac{6}{m}\right)^{N/2}.
 \tag{1}\label{eq:tail}
\]
The second inequality uses $k!\ge(k/3)^k$,
as in \texttt{Permutations.pow\_le\_factorial} in GLN's
\href{https://github.com/constantterm/gln/blob/9924a353b78b2920c20fdf585ae0e302d6206451/GaussianModel/MaassForms/HardSubspace/Permutations/PermutationCode.lean#L35}{greedy packing module}.
In fact, the $k$th term of the exponential series for $e^k$
gives $k!\ge(k/e)^k$, so $6$ can be replaced by $2e$.

Choose a word and remove its closed ball of radius $N/2$,
repeating until $G$ is covered. Each pair chosen has distance
$>N/2$. All balls have equal size by translation, so
$\card C\,B\ge\card G$. Thus for positive even $m$ we have
\[
 \card C \ \ge\ \frac{(N/2)!}{r^{N/2}}
 \ \ge\ \left(\frac{m}{2e}\right)^{N/2}
 \ \ge\ \left(\frac{m}{6}\right)^{N/2}.
\]
The last estimate implies the submitted bound when $m=2^{4n}$
and $n\ge2$, since $(m/16)^{N/2}=2^{(2n-2)N}$.

\paragraph{Classical context.}
For one block this uses the Gilbert--Varshamov bound for permutation
arrays as recorded in \cite[Theorem~1, equation~(2)]{tait}, with minimum
distance $N/2+1$. For several blocks the constraint is on the sum
of the distances. The removed neighborhoods can overlap.

\newpage
\section{An exponential-moment proof in Lean}
The checked implementation avoids a separate formalization of the
multinomial expansion by using the following equally elementary bound.

\begin{lemma}\label{lem:mgf}
For $t\ge0$ and $X$ as above,
\[
     \E(1+t)^X\le \exp(rt).
\]
\end{lemma}
\begin{proof}
For one permutation $p$, expand
$(1+t)^{\card{\mathrm{Fix}(p)}}$ as the sum of $t^{\card S}$
over $S\subseteq\mathrm{Fix}(p)$. Interchange the two finite sums.
For a fixed subset $S$, restricting $p$ to the complement
injects the permutations fixing $S$ into the permutations on
$A\setminus S$. The normalized sum is therefore at most
\[
 \sum_{j=0}^m \binom mj \frac{(m-j)!}{m!}t^j
 =\sum_{j=0}^m\frac{t^j}{j!}\le e^t.
\]
Taking the product over all $r$ blocks proves the claim.
\end{proof}

\paragraph{Choice of weight.}
For an integer minimum distance $1\le d_0\le N$,
put $k=N-d_0+1$. For any $s\ge1$, the closed ball of radius
$d_0-1$ occupies at most $\exp(r(s-1))/s^k$ of $G$ by
Lemma~\ref{lem:mgf}. When $r>0$ the logarithm of this bound
is minimized on $[1,\infty)$ at $s=\max(1,k/r)$, by differentiation.
For even $m\ge2$ and $d_0=N/2+1$, this gives $s=m/2$ and
\[
  \card C\ge e^r\left(\frac{m}{2e}\right)^{N/2}.
\]
This optimizes the displayed moment estimate, without making any
claim of optimality for the code.

\begin{proof}[Proof of Theorem~\ref{thm:main}]
Write $m=4a$, so $s=2a=2^{4n-1}$ and $N=4ra$. On the removed
ball, $s^X\ge s^{N/2}$. Since $e^2<8$, the moment bound gives
\[
  \frac{B}{\card G}\,s^{N/2}
  \le \exp(r(2a-1))\le(e^2)^{ra}\le 2^{3ra}.
\]
Hence the greedy lower bound is at least
$2^{(4n-1)2ra-3ra}=2^{(8n-5)N/4}$. The zero-block case was
settled in Section~1.
\end{proof}

\paragraph{Prior work.}
The fixed-point identity of Boston et al.\ \cite{boston}, as presented
by Cameron \cite[Corollary~6.3]{cameron}, expresses the shifted generating
function as the exponential generating function for orbits on ordered
tuples of distinct points. The symmetric group has one such orbit for
each length from $0$ through $m$. Independence therefore gives
$\E(1+t)^X=(\sum_{j=0}^m t^j/j!)^r$.
The coefficient of $t^k$ recovers Lemma~\ref{lem:moment}.
The contribution here is the explicit GLN specialization and its
formal proof.

\newpage
\section{Formalization, reproducibility, and scope}
Proofs and experiments are at
\url{https://github.com/Droptops/sharper-block-permutation-codes}.
The earlier draft (revision \texttt{3c9871a}) matches
\url{https://github.com/constantterm/gln/pull/150}
(revision \texttt{a933cfe}). That patch gives $2^{(2n-2)N}$ for
$n\ge2$ and leaves \texttt{exists\_perms} and its three callers
unchanged. Theorem~\ref{thm:main} is a further refinement.

The file \texttt{QuarterBound.lean} formalizes the specialization
in Section~3. It proves the ball estimate
\texttt{card\_close\_mul\_le\_quarters} and the indexed statement
\texttt{exists\_perms\_quarters}. The identity
\texttt{quarter\_exponent} compares the exponents for $n\ge2$.
An extension of the GLN module, \texttt{GLNWithQuarter.lean},
compiled with the original imports using Lean 4.34.1 and Mathlib
\href{https://github.com/leanprover-community/mathlib4/commit/d13f23b723b8a846827a245b89c10fc7d3f11612}{\texttt{d13f23b723b8}}.
All three axiom reports list only \texttt{propext},
\texttt{Classical.choice} and \texttt{Quot.sound}. Section~2
and the optimization over $s$ are paper arguments.

The original checks enumerate 29,924 arrangements across ten
small cases. Separate inclusion--exclusion and convolution checks
verify the new bound at $m=16,256$ for $r=0,1,2,3$. For $m=256$
and $r=1$, the two formal exponents are $512$ and $704$.
The exact count gives $\lfloor\log_2(\card G/B)\rfloor=717$.

The author's earlier work on randomized search \cite{five}
motivated the use of independent permutations. The proof requires
no ring-table result.

\paragraph{AI assistance.}
OpenAI ChatGPT and Codex assisted with derivation, formalization,
verification, literature review and writing. Gemini Neon suggested
the revised choice of weight and assisted with checking the argument
and GLN call sites. DeepSeek assisted with proof and test review.
These automated checks do not constitute peer review.

\end{document}